\documentclass[11pt,a4paper]{article}

\usepackage[T1]{fontenc}
\usepackage{lmodern}
\usepackage{amsmath,amssymb,amsthm}
\usepackage[margin=30mm]{geometry}
\usepackage{microtype}
\usepackage[hidelinks]{hyperref}
\hypersetup{
  pdftitle={Sharp variance bounds for windows and capped weights in Efron's biased coin design},
  pdfauthor={Chikun Li and Ming-Yu Deng}
}

\newcommand{\E}{\mathbb E}
\newcommand{\PP}{\mathbb P}
\newcommand{\ones}{\mathbf{1}}
\newcommand{\cov}{\operatorname{Cov}}
\newcommand{\var}{\operatorname{Var}}
\newcommand{\sgn}{\operatorname{sgn}}
\newcommand{\Cat}{\operatorname{Cat}}
\newcommand{\lam}{\lambda_{\max}}

\newtheorem{thm}{Theorem}
\newtheorem{lem}[thm]{Lemma}
\newtheorem{cor}[thm]{Corollary}

\title{\Large\bfseries Sharp variance bounds for windows and capped weights\\
  in Efron's biased coin design}
\author{Chikun Li \qquad Ming-Yu Deng$^{*}$\\[6pt]
  \normalsize School of Statistics and Applied Mathematics,\\
  \normalsize Anhui University of Finance and Economics, Bengbu 233030, China\\[4pt]
  \small $^{*}$Corresponding author\quad
  \href{mailto:my_deng@stu.ecnu.edu.cn}{\texttt{my\_deng@stu.ecnu.edu.cn}}}
\date{}

\begin{document}

\maketitle

\begin{abstract}
We determine the largest eigenvalue of the assignment covariance matrix
on every consecutive window in Efron's biased coin design. For a trial
started in balance, the normalized difference on the first complete
pair of positions $2j+1,2j+2$ in the window maximizes the variance
among unit vectors whenever such a pair exists.
For a full sample of size $n\ge2$ the maximum is $2p$, proving a
conjecture of Markaryan and Rosenberger. Here $p$ is the probability
of assigning the underrepresented treatment. Random cuts at returns
to balance give independent blocks of exchangeable assignments
conditional on the cuts. We use this representation to find the exact
full-sample maximum under a cap on each squared weight and, for
$1/2<p<1$, to characterize all maximizers. For a stationary start
and fixed $p>1/2$, the relative shortfall of the largest eigenvalue
from $1+(2p-1)^2$ is $\pi^2/(4m^2)+O(m^{-3})$ as the window length
$m$ tends to infinity.
\end{abstract}


\section{Introduction}

In a sequential trial with two treatments, Efron's biased coin design
\cite{E} favors the treatment that has been assigned less often. This rule
limits the imbalance in group sizes but introduces dependence between
assignments. To see how this dependence affects a fixed covariate, code
the assignments as signs $T_i$ and let $x_i$ be the covariate values,
scaled so that $\sum_i x_i^2=1$. The variance of $\sum_i x_iT_i$ measures
susceptibility to accidental bias \cite{E,MR}. Under independent fair
assignments this variance is one for every $x$. Under the biased coin
design its maximum over $x$ is the largest eigenvalue of the assignment
covariance matrix.

Suppose the trial starts in balance and the coin favors the
underrepresented treatment with probability $p\ge1/2$. The first two
assignments differ with probability $p$, so $(T_1-T_2)/\sqrt{2}$ has
variance $2p$. Markaryan and Rosenberger
\cite[Theorem~4.1 and Appendix~C]{MR} identified the corresponding
eigenvector. They verified maximality for $n=2$, noted that $n=3,4$
can be checked directly, and conjectured that $2p$ is the largest
eigenvalue for every $n\ge2$. Baldi Antognini et al.\
\cite[p.~3764]{B} used the value $2p$ to express the excess variance
due to accidental bias as $2p-1$.

We consider a more general question. If the weights are supported on a
consecutive window of subjects, how does the maximum depend on the
location and length of the window? We show that as soon as the window
contains a complete pair of the form $(2j+1,2j+2)$, the first such pair
determines the maximum. Extending the window to the right then has no
effect. The full-sample conjecture follows by taking a window that starts
with the first subject.

The covariance structure in Markaryan and Rosenberger
\cite[Proposition~3.1]{MR} already identifies the differences on complete
pairs as eigenvectors. To compare them with all other directions, we
select some of the returns to balance at random. Conditional on these
returns, the assignment sequence splits into independent blocks of
exchangeable signs. For the full sample, Corollary~\ref{bounded} gives
the exact maximum when each $x_i^2$ is capped. For $1/2<p<1$, every
maximizer fills successive pairs up to the cap, with opposite weights
within each pair. An unpaired last subject receives any remaining
squared weight.

For the stationary covariance sequence, Steele \cite{S} showed that
the spectral density, in Efron's normalization, has maximum $1+(2p-1)^2$.
In Theorem~\ref{stat} we use the first-return distribution to give
finite-window bounds and an elementary derivation of the leading
term of the gap with an $O(m^{-3})$ remainder. The asymptotic
estimate also follows from Widom's theorem on extreme Toeplitz
eigenvalues \cite{W58}.

\section{Maximum variance on a consecutive window}\label{sec:window}

Let $D_0=0$ and $D_i=\sum_{j=1}^i T_j$, where $T_i\in\{-1,1\}$.
Write $q=1-p$ and $\delta=2p-1$, with $1/2\le p\le1$. The design is
specified by
\[
 \PP(T_{i+1}=1\mid T_1,\ldots,T_i)=
 \begin{cases}
   p   & \text{if }D_i<0,\\
   1/2 & \text{if }D_i=0,\\
   q   & \text{if }D_i>0.
 \end{cases}
\]
There is no constraint on the final imbalance. Symmetry under reversal
of all signs gives $\E T_i=0$ for every $i$.

For integers $s\ge0$ and $m\ge1$, let
\[
 W=\{s+1,\ldots,s+m\},\qquad
 C_{s,m}=\cov\big((T_i)_{i\in W}\big).
\]
The design continues from $D_s$ and the covariance averages over the
first $s$ assignments. We index the coordinates of vectors on $W$ by
their original positions and denote the corresponding unit vectors by
$e_i$. Call $(2j+1,2j+2)$ an aligned pair. In terms of the return
probabilities $u_j=\PP(D_{2j}=0)$, define
\[
 a_j=\delta(2p u_j-\delta)\quad (j\ge0),\qquad
 b_j=\delta(u_j-\delta)\quad (j\ge1).
\]

\begin{thm}\label{main}
Let $k=\lceil s/2\rceil$. For every $m\ge1$,
\begin{equation}\label{formula}
 \lam(C_{s,m})=
 \begin{cases}
  1 & m=1,\\
  1+b_k & m=2 \text{ and } s \text{ odd},\\
  1+a_k & \text{otherwise}.
 \end{cases}
\end{equation}
If $W$ contains a complete aligned pair, then
$(e_{2k+1}-e_{2k+2})/\sqrt{2}$ is a maximizing unit vector. For $m=2$
and odd $s$, the normalized difference on the two available positions
is a maximizer. The largest eigenvalue is simple for $1/2<p<1$.
\end{thm}

Since $u_0=1$, Theorem~\ref{main} gives $\lam(C_{0,n})=1+a_0=2p$ for
$n\ge2$. To illustrate the effect of the starting position, take $p=2/3$.
The maximum is $4/3$ for the first two subjects. If we skip one or two
subjects, the maximum is $32/27$ for every $m\ge3$. The two positions
$(2,3)$ alone give $10/9$.

\section{Random cuts at returns to balance}\label{sec:cuts}

Fix an even horizon $N\ge2$. A cut after an even time leaves each aligned
pair intact. The following choice of cuts makes the conditional covariances
particularly simple.

\begin{lem}\label{mix}
Let $1/2<p<1$. Given the assignments, place a cut independently with
probability $\delta$ at each time $i$ with $0<i<N$ and $D_i=0$.
Conditional on the set of cuts $\mathcal C$, the resulting blocks are
independent. Within each block the assignments are exchangeable with
conditional mean zero. For a block $B$ of length $\ell$ and sum
$H_B=\sum_{i\in B}T_i$, the conditional covariance matrix is
\begin{equation}\label{block}
 (1+c_B)I_\ell-c_B\ones\ones^\top,\qquad
 c_B=\frac{\ell-\E(H_B^2\mid\mathcal C)}{\ell(\ell-1)}>0,
\end{equation}
where $\ones$ is the vector of ones of length $\ell$.
\end{lem}

\begin{proof}
Let $T=(T_1,\ldots,T_N)$. For a fixed sign sequence $t$, write
$D_i(t)=\sum_{h=1}^i t_h$ and put $\eta=\sqrt{q/p}$. An outward move
increases the absolute imbalance by one. There are $(N+|D_N(t)|)/2$
outward moves. If we assign weight $q$ to each outward move and $p$ to
each inward move, every departure from zero requires a correction factor
$1/(2q)$. Accounting separately for the first departure gives
\begin{equation}\label{product}
 \PP(T=t)=\frac{(pq)^{N/2}}{2q}\,\eta^{|D_N(t)|}
 \prod_{j=1}^{N/2-1}
 \left(1+\frac{\delta}{2q}\,\ones_{\{D_{2j}(t)=0\}}\right).
\end{equation}

Expanding the product gives one term for each subset of the internal
returns. Given the path, the fraction of the mass that selects a
particular return is $[\delta/(2q)]/[1+\delta/(2q)]=\delta$, independently
of the other returns. Thus the term for a fixed cut set is the joint
mass of the path and that set. At each unselected internal return
the factor $1-\delta=2q$ cancels the correction for departure from
zero. Hence only the selected returns impose constraints.

All blocks except the last must therefore have sum zero. In particular,
$D_N(t)$ is the sum of the last block. For a fixed cut set the mass
factors into a constant on each balanced block and a factor proportional
to $\eta^{|H_B|}$ on the last block. Normalization gives independence.
Each factor is invariant under permutations and simultaneous sign
reversal within its block. The conditional means vanish, and expanding
$H_B^2$ gives the matrix in \eqref{block}.

It remains to prove strict positivity of $c_B$ for the last block.
Let $U,V$ be independent copies of the absolute sum of $\ell$ independent
fair signs. Since $0<\eta<1$ and $\ell$ is even and at least two,
\[
 \E\big[(\eta^U-\eta^V)(U^2-V^2)\big]<0.
\]
Indeed, the integrand is nonpositive and is strictly negative when
$U\ne V$, an event of positive probability. Since $\E U^2=\ell$, this
gives $\E(H_B^2\mid\mathcal C)=\E[\eta^U U^2]/\E[\eta^U]<\ell$.
\end{proof}

Let $B(i)$ be the block containing $i$. The zero conditional means in
Lemma~\ref{mix} imply that, for $i\ne j$,
\begin{equation}\label{cov}
 -\cov(T_i,T_j)=\E\big[c_{B(i)}\,\ones_{\{j\in B(i)\}}\big].
\end{equation}
For an aligned pair $(i,i+1)$ the indicator is one. Swapping the two
assignments preserves the law, so $e_i-e_{i+1}$ is an eigenvector of
every window containing this pair, with eigenvalue
$1-\cov(T_i,T_{i+1})$.

This last conclusion can also be read directly from
\cite[Proposition~3.1]{MR}. At an even horizon, each off-diagonal
$2\times2$ block of the covariance matrix is constant. Thus the two
columns of a pair agree outside that pair, and restricting to a window
preserves this equality.

The block structure alone does not determine the largest eigenvalue.
For example, let $J$ denote the $2\times2$ matrix of ones and consider
the correlation matrix
\[
 \begin{pmatrix} I_2 & -J/4 \\ -J/4 & I_2 \end{pmatrix}.
\]
Both pair differences have eigenvalue one, whereas
$(1,1,-1,-1)^\top$ has eigenvalue $3/2$ and the vector of ones has
eigenvalue $1/2$. This example illustrates why one must also control
the variance of linear combinations of pair sums.

To bound the variance in other directions, sum the conditional quadratic
forms in \eqref{block}. For $y\in\mathbb R^N$ this gives
\begin{equation}\label{loss}
 y^\top C_{0,N}y=\sum_{i=1}^N (1+\E c_{B(i)})y_i^2
 -\E\sum_B c_B\Big(\sum_{i\in B}y_i\Big)^2.
\end{equation}
By \eqref{cov}, each diagonal coefficient in the first sum equals twice
the probability that the corresponding aligned pair disagrees. Given the
imbalance just before the pair, this probability is $p$ at a tie and
$2pq\le p$ at a nonzero even state. Dropping the last term already gives
the bound $2p\|y\|_2^2$, attained by $e_1-e_2$. A sharper bound on a
window requires comparing successive pairs and accounting for any
unpaired position at its left endpoint.

Markaryan and Rosenberger \cite[Eq.~(2.2) and Corollary~2.1]{MR}
give formulas for the return probabilities and assignment covariances.
We derive the adjacent covariances in a form that makes their ordering
explicit.

\begin{lem}\label{two}
Let $1/2<p<1$. Then
\[
 -\cov(T_{2j+1},T_{2j+2})=a_j\quad(j\ge0),\qquad
 -\cov(T_{2j},T_{2j+1})=b_j\quad(j\ge1).
\]
The sequence $a_j$ decreases strictly from $\delta$ to $\delta^2$,
and $a_j-b_j=\delta^2 u_j>0$ for $j\ge1$.
\end{lem}

\begin{proof}
From $D_{2j}=0$, the next two signs have expected product $-\delta$.
From a nonzero even state, the first move cannot reach zero, so the
conditional mean of the second sign is the same for either first sign.
The expected product is then $\delta^2$. Averaging gives
$a_j=\delta u_j-\delta^2(1-u_j)$.

For the second identity use
$\E(T_{2j+1}\mid D_{2j})=-\delta\sgn(D_{2j})$, with $\sgn(0)=0$.
Given $D_{2j-1}$, the mean of $T_{2j}\sgn(D_{2j})$ is $q$ when
$|D_{2j-1}|=1$ and $-\delta$ otherwise. The former event has probability
$u_j/p$, since a return then occurs with probability $p$. The
unconditional mean is $(q+\delta)u_j/p-\delta=u_j-\delta$, yielding
the formula for $b_j$.

Write $\PP_0$ and $\E_0$ for probability and expectation when $D_0=0$,
and let $\tau=\inf\{i\ge1:D_i=0\}$. Conditional on either first sign,
a first return at $2j$ requires a path of length $2j-2$ in $|D|$ from
one to one staying at or above one, followed by an inward move. The
number of such paths is the Catalan number $\Cat_{j-1}$, where
$\Cat_i=\binom{2i}{i}/(i+1)$. Hence
\[
 \PP_0(\tau=2j)=\Cat_{j-1}p^j q^{j-1},\qquad
 F(z)=\E_0[z^{\tau/2}]=\frac{1-\sqrt{1-4pqz}}{2q}.
\]
Renewal at zero gives, for $|z|<1$,
\[
 \sum_{j\ge0}u_jz^j=\frac{1}{1-F(z)}
  =\frac{\sqrt{1-4pqz}+\delta}{2p(1-z)}.
\]
Multiplying by $1-z$ and comparing coefficients gives
\[
 u_j=1-\sum_{i=1}^{j}\Cat_{i-1}p^{i-1}q^i.
\]
All the decrements are positive. Since $4pq<1$, their generating
series converges at $z=1$ and their sum is $q/p$. Thus
$u_j\downarrow\delta/p$. Substitution gives the remaining assertions.
\end{proof}

\begin{proof}[Proof of Theorem~\ref{main}]
Take $1/2<p<1$ and an even $N\ge s+m$. For $m=1$ the variance is one.
If $m=2$ and $s$ is odd, the off-diagonal entry is $-b_k$ by
Lemma~\ref{two}. It is strictly negative by \eqref{cov}, since the
empty cut set has positive probability. Thus the normalized difference
gives the simple largest eigenvalue $1+b_k$.

In all remaining cases the window contains pair $k$, and its difference
gives the eigenvalue $1+a_k$. To bound the other directions, restrict
each conditional covariance in \eqref{block} to $B\cap W$.
A singleton contributes exactly one on its diagonal. On larger
intersections we drop the negative rank-one term. Taking expectations
gives the positive semidefinite bound
\begin{equation}\label{cap}
 C_{s,m}\preceq\operatorname{diag}_{i\in W}(1+\gamma_i),\qquad
 \gamma_i=\E\big[c_{B(i)}\,\ones_{\{|B(i)\cap W|\ge2\}}\big].
\end{equation}
For any position $i$ belonging to pair $j\ge k$,
$\gamma_i\le \E c_{B(i)}=a_j\le a_k$ by \eqref{cov} and
Lemma~\ref{two}. This includes a position whose mate lies beyond the
right endpoint.

If $s$ is odd, the only position left to consider is $2k$. Its block
meets $W$ in at least two places exactly when it contains $2k+1$.
Consequently $\gamma_{2k}=b_k<a_k$. The strict decrease of $a_j$ now
forces every maximizing vector to vanish outside pair $k$. On this
pair the off-diagonal entry is $-a_k<0$, which proves simplicity.

At $p=1/2$ the signs are independent. At $p=1$ the aligned pairs are
independent copies of $(U,-U)$ for a fair sign $U$. Both cases give
\eqref{formula} directly.
\end{proof}

For each fixed $m\ge3$, \eqref{formula} gives
$\lam(C_{s,m})\to 1+\delta^2$ as $s\to\infty$. For $m=2$ the limits
along even and odd $s$ are $1+\delta^2$ and $1+\delta^2 q/p$,
respectively. At $p=2/3$ these are $10/9$ and $19/18$. Thus the
starting parity can still matter after a long delay. Even when both
parities give the same limiting maximum for $m\ge3$, the stationary
maximum is strictly smaller for each finite $m$ if $p>1/2$, as we show
in Section~\ref{sec:stat}.

\section{Caps on individual weights}\label{sec:caps}

For the full sample, the gap between the two largest eigenvalues
quantifies how much variance is lost by moving away from the first
pair.

\begin{cor}\label{second}
For $n\ge4$ and $1/2<p<1$, the second largest eigenvalue of $C_{0,n}$,
counting multiplicities, is $2p-2pq\delta$. For
$v=(e_1-e_2)/\sqrt2$ and any unit vector $x$,
\[
 2p-x^\top C_{0,n}x\ \ge\ 2pq\delta\big(1-|\langle x,v\rangle|^2\big).
\]
\end{cor}

\begin{proof}
Deleting the first coordinate gives $C_{1,n-1}$, whose largest
eigenvalue is $1+a_1=2p-2pq\delta$ by Theorem~\ref{main}.
Interlacing gives this value as an upper bound on the second
eigenvalue of $C_{0,n}$. The contrast $e_3-e_4$ attains the bound
on $v^\perp$. Decomposing $x$ along $v$ and $v^\perp$ gives the
inequality.
\end{proof}

For a centered covariate, take $x_i$ proportional to its deviation from
the sample mean, with $\|x\|_2=1$. A cap $h$ on $x_i^2$ limits the
fraction of the total sum of squares carried by any subject. We first
allow arbitrary unit vectors and then impose centering.

For $n\ge2$ and $1/n\le h\le1$, put $m=\lfloor n/2\rfloor$ and
\[
 t_j=\min\{2h,(1-2jh)_+\}\quad(0\le j<m),\qquad r=(1-2mh)_+,
\]
where $y_+=\max(y,0)$. The quantities $t_j$ allocate squared norm to
successive pairs up to capacity $2h$. For odd $n$, the last position
receives the remainder $r$.

\begin{cor}\label{bounded}
For either parity of $n$,
\begin{equation}\label{weights}
 \max_{\|x\|_2=1,\ \max_i x_i^2\le h}x^\top C_{0,n}x
   =1+\sum_{j=0}^{m-1}a_jt_j .
\end{equation}
The maximum is attained by every vector of the form
\[
 (x_{2j+1},x_{2j+2})=\varepsilon_j\sqrt{t_j/2}\,(1,-1)
 \quad(0\le j<m),\qquad
 x_n=\varepsilon_*\sqrt r\quad(n\ \text{odd}),
\]
where the signs $\varepsilon_j,\varepsilon_*\in\{-1,1\}$ can be
chosen independently. For $1/2<p<1$ these are all the maximizers.
A centered unit vector satisfying the cap exists if and only if
$r=0$, equivalently if $n$ is even or $h\ge1/(n-1)$. In that case
the constraint $\sum_i x_i=0$ leaves the maximum unchanged.
\end{cor}

\begin{proof}
First take $1/2<p<1$. For any feasible $x$, set
$z_j=x_{2j+1}^2+x_{2j+2}^2$ for $j<m$ and
$z_m=1-\sum_{j<m}z_j$. Since $z_j\le2h$ for $j<m$, we have
$z_m\ge r$. We claim that
\[
 x^\top C_{0,n}x \le 1+\sum_{j<m} a_j z_j+a_m(z_m-r).
\]
For even $n$, $z_m=r=0$ and \eqref{loss} gives the claim immediately.

Suppose $n$ is odd. For every set $A$ of odd cardinality $d$ among
the first $n$ positions,
\[
 \sum_{i\in A}x_i^2-\Big(\sum_{i\in A}x_i\Big)^2\le (d-1)h.
\]
Indeed, the left side is affine in each coordinate separately, so its
maximum on $[-\sqrt h,\sqrt h]^d$ is attained at a vertex. At every
vertex the absolute sum is at least $\sqrt h$ since $d$ is odd.
The squares outside $A$ total at most $(n-d)h$. It follows that
\[
 \Big(\sum_{i\in A}x_i\Big)^2\ge\max\{0,1-(n-1)h\}=r.
\]
Taking $A$ to be the full set proves that centering requires $r=0$.

Append a zero to $x$ and apply \eqref{loss} with $N=n+1$. The last
block contains both $n$ and $n+1$, so $A=B(n)\setminus\{n+1\}$ has
odd cardinality for every cut set. The loss from this block is at
least $c_{B(n)}r$ before averaging, hence at least $ra_m$ in
expectation. This proves the claim.

The nonnegative masses $z_0,\ldots,z_{m-1},z_m-r$ total
$1-r\le2mh$. Since $a_0>\cdots>a_m$, moving mass from a later
position to an earlier pair with spare capacity strictly increases
the linear bound. Its unique maximizing allocation is $z_j=t_j$
for $j<m$ and $z_m=r$.

Every displayed sign choice is feasible since $r\le h$ by $nh\ge1$.
The pair differences are orthogonal eigenvectors, each orthogonal
also to the last coordinate vector when $n$ is odd. That coordinate
has variance one. Thus each choice attains \eqref{weights} and is
centered if $r=0$.

Conversely, equality requires the maximizing allocation and zero
expected loss in \eqref{loss} after deducting $c_{B(n)}r$ in the odd
case. The remaining loss is nonnegative for every cut set. With
$N=2\lceil n/2\rceil$, all internal even times are cuts with probability
$(p\delta)^{N/2-1}>0$, since each of the first $N/2-1$ pairs must
return to zero and that return must be selected. On this event every
complete pair is a separate block with $c_B>0$. Its two weights must
therefore sum to zero. Together with the allocation this forces the
stated form. The upper bound for each fixed $x$ and attainment by the
displayed vectors extend to $p=1/2$ and $p=1$ by continuity.
\end{proof}

For example, when $p=2/3$ and $n=4$, the maximum decreases from $4/3$
to $34/27$ under the cap $h=1/4$. The four maximizers then have
the form $(u,-u,v,-v)/2$ with $u,v\in\{-1,1\}$. For general $n$,
the next bound
describes the effect of a small cap without requiring the individual
return probabilities. Put $L=1+\delta^2$.

\begin{cor}\label{uniform}
For every unit vector $x$ of length $n\ge2$,
\[
 x^\top C_{0,n}x\le L+4pq\|x\|_\infty^2 .
\]
For fixed $1/2<p<1$, the coefficient $4pq$ cannot be reduced uniformly
in $n$, even for centered vectors.
\end{cor}

\begin{proof}
Suppose $1/2<p<1$. By Lemma~\ref{two},
$a_j-\delta^2=2p\delta(u_j-\delta/p)$. Writing $u_j-\delta/p$ as the
sum of all decrements after $j$ and interchanging nonnegative sums gives
\[
 \sum_{j\ge0}(a_j-\delta^2)
 =2\delta\sum_{i\ge1} i\Cat_{i-1}(pq)^i
 =\frac{2\delta pq}{\sqrt{1-4pq}}=2pq.
\]
The second equality follows by differentiating
$\sum_{i\ge1}\Cat_{i-1}z^i=(1-\sqrt{1-4z})/2$ at $z=pq$.
In \eqref{weights}, take $h=\|x\|_\infty^2$ and use $\sum_j t_j\le1$
and $t_j\le2h$ to obtain
\[
 x^\top C_{0,n}x\le L+2h\sum_{j\ge0}(a_j-\delta^2)=L+4pqh.
\]
The endpoint bounds follow by continuity.

For even $n$, the centered vector $x_i=(-1)^i/\sqrt n$ attains
\eqref{weights} at $h=1/n$. Consequently
\[
 n\big(x^\top C_{0,n}x-L\big)
 =2\sum_{j=0}^{n/2-1}(a_j-\delta^2)\longrightarrow4pq,
\]
which proves sharpness.
\end{proof}

\section{Stationary windows}\label{sec:stat}

For fixed $1/2<p<1$ and even $n$, the maximum under equal absolute
weights approaches $L$ from above at order $n^{-1}$ when the trial
starts in balance. With a stationary start, even the unrestricted
maximum approaches $L$ from below. We now bound the gap and
derive its asymptotic expansion to leading order.

Let $1/2<p\le1$ and let $D_0$ have the invariant distribution of the
imbalance chain, with $D_i=D_{i-1}+T_i$. Given $D_0,T_1,\ldots,T_i$,
we draw $T_{i+1}$ using the rule in Section~\ref{sec:window} at
state $D_i$. Detailed balance gives
\[
 \pi_0=\frac{\delta}{2p},\qquad
 \pi_{\pm j}=\frac{\pi_0}{2p}\left(\frac qp\right)^{j-1}
 \quad (j\ge1).
\]
At $p=1$ the probabilities at $0,1,-1$ are $1/2,1/4,1/4$,
respectively. In this section $\PP$ and $\E$ refer to the stationary
law, and $\PP_0$ denotes the law starting from $D_0=0$.

Let $R_m$ be the covariance matrix of $m$ successive assignments in
stationarity. By sign symmetry and Ces\`aro convergence of the law of
the imbalance started at zero,
\[
 R_m=\lim_{M\to\infty}\frac1M\sum_{s=0}^{M-1}C_{s,m}.
\]
This averages the covariance matrices over both phases of the
period-two chain before taking the largest eigenvalue.

\begin{thm}\label{stat}
Let $1/2<p\le1$, $m\ge1$ and $\theta=\pi/(m+1)$. Then
\[
 \delta^3(1-\cos\theta)\le L-\lam(R_m)
 \le\min\left\{\frac{\delta^2}{m},\,\frac L2(1-\cos\theta)\right\}.
\]
At $p=1$ the gap equals $1-\cos\theta$. For each fixed $p\in(1/2,1]$,
\begin{equation}\label{exact}
 L-\lam(R_m)=\frac{L\pi^2}{4m^2}+O(m^{-3})
 \qquad(m\to\infty).
\end{equation}
The implied constant may depend on $p$.
\end{thm}

In particular, $m^2(1-\lam(R_m)/L)\to\pi^2/4$. This convergence
is not uniform in $p$. Taking $\delta=1/m$ makes the scaled
relative gap at most $1/(mL)$.

\begin{proof}
Write $\rho_j=\E(T_1T_{j+1})$, $d_0=\delta^2$ and $d_j=-\rho_j$ for
$j\ge1$. Following the convexity argument of Steele \cite{S} for
Efron's stationary covariances \cite[Theorem~4]{E}, we express the
second differences of $d_j$ in terms of first returns. For
$\tau=\inf\{i\ge1:D_i=0\}$ we have
\begin{equation}\label{diff}
 d_{j-1}-2d_j+d_{j+1}=\delta^2\pi_0\PP_0(\tau=j)=:w_j,\qquad j\ge1 .
\end{equation}

To verify \eqref{diff}, reversibility gives
$\E(T_1\mid D_1)=\delta\sgn D_1$, while the forward transition rule
gives $\E(T_{j+1}\mid D_j)=-\delta\sgn D_j$. By the Markov property,
\[
 d_j=\delta^2\E(\sgn D_1\sgn D_j),\qquad j\ge1.
\]
If the chain visits zero in $[1,j]$, the conditional mean of
$\sgn D_j$ given the path up to the first such visit is zero by
symmetry. Otherwise the sign persists. It follows that
\[
 d_j=\delta^2\PP(D_i\ne0,\ 1\le i\le j),
\]
where the condition is vacuous for $j=0$. Reversing a stationary
path with $D_1,\ldots,D_j$ nonzero and $D_{j+1}=0$ gives
\[
 d_j-d_{j+1}=\delta^2\pi_0\PP_0(\tau>j),\qquad j\ge0.
\]
Taking differences proves \eqref{diff}.

Only even indices contribute, and $\PP_0(\tau=2)=p$ gives
$w_2=\delta^3/2$. Since $d_j\to0$ by recurrence, summing \eqref{diff}
twice gives $d_j=\sum_{n>j}(n-j)w_n$. We also have
\[
 \sum_{n\ge1}n^2w_n=d_0+2\sum_{j\ge1}d_j=L.
\]
The first equality follows by exchanging nonnegative sums. For the
second, use
\[
 \frac{\var(D_m-D_0)}{m}
 =1-2\sum_{j=1}^{m-1}(1-j/m)d_j.
\]
The left side tends to zero since the invariant law has finite second
moment. Monotone convergence now yields $2\sum_{j\ge1}d_j=1$.

Let $S$ be the right shift on $\ell^2(\mathbb Z)$, so
$(Sx)_i=x_{i-1}$. Extend $x\in\mathbb R^m$ by zeros, set
$y_i=(-1)^ix_i$, and define $v_k=\sum_{j=0}^{k-1}S^{2j}y$.
Expanding squared norms yields
\begin{equation}\label{energy}
 \begin{aligned}
 x^\top(LI-R_m)x
 &=\sum_{k\ge1}w_{2k}\left\|\sum_{j=0}^{2k-1}S^jx\right\|_2^2\\
 &=\sum_{k\ge1}w_{2k}\|(I-S)v_k\|_2^2 .
 \end{aligned}
\end{equation}
Indeed, the matrix of the first sum has entry
$\sum_{2k>j}(2k-j)w_{2k}=d_j$ at lag $j\ge0$, including
$d_0=L-1$ on the diagonal. For the second equality, alternating
the signs turns $S$ into $-S$, and pairing consecutive powers gives
$(I-S)\sum_{j=0}^{k-1}S^{2j}$.

Keeping only $k=1$ gives a lower bound on \eqref{energy}. For the
upper bound, the triangle inequality gives
$\|(I-S)v_k\|_2\le k\|(I-S)y\|_2$.
Since $\sum_{k\ge1} k^2 w_{2k}=L/4$, we obtain
\[
 \frac{\delta^3}{2}\|(I-S)y\|_2^2
 \le x^\top(LI-R_m)x
 \le\frac L4\|(I-S)y\|_2^2.
\]
Equivalently, if $A$ has $1/2$ on both first off-diagonals and zeros
elsewhere, then
\[
 (L/2)(I-A)\preceq R_m\preceq LI-\delta^3(I+A).
\]
For a unit vector supported on $r$ consecutive sites, the minimum
squared norm of its first difference with zero padding is
\[
 \mu_r=2\left(1-\cos\frac{\pi}{r+1}\right).
\]
This follows from the sine eigenvectors of the tridiagonal matrix with
diagonal $2$ and adjacent entries $-1$. Minimizing the bounds for
\eqref{energy} with $r=m$ gives the two cosine bounds, which coincide
at $p=1$.

For the other upper bound, take $y$ constant $1/\sqrt m$ on its
interval. Then $(I-S)y$ consists of two opposite masses $m$ sites
apart. In $(I-S)v_k$, contributions from different even shifts can
overlap only with opposite signs. Hence
$\|(I-S)v_k\|_2^2\le2k/m$, giving the upper bound
$\sum_{k\ge1}2kw_{2k}/m=d_0/m$.

To prove \eqref{exact}, fix $p>1/2$ and take a unit minimizer in
\eqref{energy}. Write $G_m=L-\lam(R_m)$ and $\Delta=I-S$.
The bounds $w_2\|\Delta y\|_2^2\le G_m\le L\mu_m/4$ give
$\|\Delta y\|_2=O(m^{-1})$. Each $v_k$ is supported on an interval
of length $r_k=m+2k-2$, so
$G_m\ge\sum_{k\ge1}w_{2k}\mu_{r_k}\|v_k\|_2^2$. Thus
\[
 0\le\frac L4\mu_m-G_m
 \le\sum_{k\ge1}w_{2k}\left\{
 k^2(\mu_m-\mu_{r_k})+\mu_m(k^2-\|v_k\|_2^2)\right\},
\]
where we used $\sum_k k^2w_{2k}=L/4$ and $\|v_k\|_2\le k$.
For real $t\ge m$ we have $0\le-\mu_t'\le2\pi^2/(m+1)^3$, whence
$\mu_m-\mu_{r_k}\le4\pi^2(k-1)/(m+1)^3$. Also, telescoping the
shifts gives
\[
 k^2-\|v_k\|_2^2
 \le 2k\|ky-v_k\|_2
 \le 2k\sum_{j=0}^{k-1}2j\|\Delta y\|_2
 =2k^2(k-1)\|\Delta y\|_2.
\]
Since $\mu_m\le\pi^2/(m+1)^2$, the expression in braces is bounded
by $C(p)k^2(k-1)/(m+1)^3$, with $C(p)$ independent of $k$ and $m$.
For $p<1$ the first-return formula in the proof of Lemma~\ref{two}
gives exponential decay of $w_{2k}$ since $4pq<1$. At $p=1$ only
$w_2$ remains. Hence $\sum_k k^3w_{2k}<\infty$ and
$G_m=L\mu_m/4+O(m^{-3})$. Expanding the cosine proves \eqref{exact}.
\end{proof}

For comparison, let $D=\operatorname{diag}((-1)^i)_{i=1}^m$.
By \eqref{energy}, $DR_mD$ is the Toeplitz matrix with symbol
\[
 f(\theta)=L-|1-z|^2 b(z),\qquad
 b(z)=\sum_{k\ge1}w_{2k}\left|\sum_{j=0}^{k-1}z^{2j}\right|^2,
 \qquad z=e^{i\theta}.
\]
Since $b(z)\ge w_2>0$ and $b(1)=L/4$, the maximum of $f$ is $L$,
attained only at $0$ modulo $2\pi$, and $-f''(0)=L/2$. The symbol
is real and even, and the decay of the weights allows termwise
differentiation of any order. The leading term
in \eqref{exact} follows from the formula of Kac, Murdock and
Szeg\H{o} \cite{K} as stated in \cite[Eq.~(1)]{BW}. In fact, $f$
satisfies Condition~A of Widom \cite{W58}. His Theorem~2.1, with
$n+1=m$ and $\nu=1$ in his notation, gives \eqref{exact} and
also identifies the coefficient of $m^{-3}$.

\end{document}